\documentclass[11pt,a4paper,reqno,twoside]{amsart}
\usepackage[T1]{fontenc}
\usepackage{lmodern}
\usepackage{amsmath,amssymb,amsthm,mathtools,mathrsfs}
\usepackage[margin=25mm,headheight=12pt,headsep=12pt]{geometry}
\usepackage{microtype}
\usepackage[hidelinks,unicode,bookmarksnumbered=true]{hyperref}
\usepackage{bookmark}
\hypersetup{
  pdftitle={A Stronger Inequality Implying Durfee's Conjecture},
  pdfauthor={Siyuan Fu and Huaiqing Zuo},
  pdfsubject={A sharp lower bound for the Milnor number in terms of geometric genus and multiplicity},
  pdfkeywords={Milnor number, geometric genus, multiplicity, tangent cone, Durfee's conjecture}
}

\theoremstyle{plain}
\newtheorem*{maintheorem}{Main Theorem}
\newcommand{\mainthmref}{\hyperref[thm:main]{Main Theorem}}
\newtheorem{theorem}{Theorem}[section]
\newtheorem{proposition}[theorem]{Proposition}
\newtheorem{lemma}[theorem]{Lemma}
\newtheorem{corollary}[theorem]{Corollary}
\theoremstyle{definition}
\newtheorem{definition}[theorem]{Definition}
\theoremstyle{remark}
\newtheorem*{remark}{Remark}
\numberwithin{equation}{section}
\allowdisplaybreaks[1]
\title[A Stronger Inequality Implying Durfee's Conjecture]{A Stronger Inequality Implying Durfee's Conjecture}

\author{Siyuan Fu}
\address{Weiyang College, Tsinghua University, Beijing, China}
\email{fusy24@mails.tsinghua.edu.cn}

\author{Huaiqing Zuo}
\address{Department of Mathematical Sciences, Tsinghua University, Beijing 100084, China}
\email{hqzuo@mail.tsinghua.edu.cn}
\date{}

\begin{document}

\begin{abstract}
Let $X\subset(\mathbb C^N,0)$ be an isolated hypersurface singularity
of multiplicity $m\ge2$, with $N\ge3$. Let $\mu$ denote its Milnor
number and $p_g$ its geometric genus. We propose a proof of the sharp
inequality
\[
        \mu-N!\,p_g\ \ge\ (m-1)^N-N!\binom mN.
\]
Equality holds precisely when the projectivized tangent cone of $X$
is smooth. The right-hand side is at least $(m-1)^{N-2}>0$, so the
inequality implies Durfee's conjecture for hypersurfaces and its
higher-dimensional analogue. For surfaces the bound is
$\mu-6p_g\ge m-1$.

In ambient dimension three we use the contact orders of the sheets
of a finite projection. In higher dimensions we compare ranks using
a pole filtration and the Frobenius map.

\medskip
\noindent\textit{Use of AI.} We used OpenAI ChatGPT to search for
counterexamples and explore alternative approaches. ChatGPT developed
and simplified the arguments for the inequality and the equality case.
We organize these arguments into an article with the help of ChatGPT.


\end{abstract}

\maketitle

\begingroup
\linespread{0.93}\small
\tableofcontents
\endgroup
\clearpage

\section{Introduction}\label{sec:intro}

In 1978 Durfee \cite[Conjecture~5.3]{Durfee} conjectured that the
Milnor number $\mu$ and the geometric genus $p_g$ of a complete
intersection surface germ with at most an isolated singularity satisfy
$6p_g\le\mu$, with equality only at a smooth point.

K.~Saito subsequently asked whether every isolated hypersurface
singularity $X=(f=0)\subset(\mathbb C^N,0)$ with $N\ge3$ satisfies
$N!\,p_g<\mu$ (see \cite[(1.1)]{EF26}). Jihao Liu
\cite[Theorem~1.2]{Liu26} and Rong Du \cite[Theorem~1]{Du26} have
recently claimed proofs of this inequality in the surface case
($N=3$) and in higher dimensions ($N\ge4$), respectively.

In 1993 Xu and Yau \cite[Theorem~A]{XY93} sharpened Durfee's bound
to $\mu-6p_g\ge m-1$ for weighted homogeneous surface singularities
of multiplicity $m$. In 1995 Yau proposed an extension to arbitrary
ambient dimension, the Yau Geometric Conjecture (YGC) \cite[p.~215]{YZ15}.
Among weighted homogeneous hypersurfaces with fixed $N$ and $m$,
the minimum of $\mu-N!\,p_g$ is attained precisely when $f$ is
right equivalent to a homogeneous polynomial.

By 2018 the YGC was known for $3\le N\le6$. Lin, Raghuvanshi, Yau
and Zuo \cite[Theorem~1.10 and \S4]{LRYZ18} settled the case $N=6$,
using \cite[Theorem~C]{YZ15} for $p_g=0$. Fu, Yau and Zuo
\cite[Theorem~A]{FYZ26} subsequently proved the YGC for all $N\ge3$.

We show that the same minimum holds for all isolated hypersurface
singularities. It is attained by the cone over a smooth hypersurface
of degree $m$ in $\mathbb P^{N-1}$, for which $\mu=(m-1)^N$ and
$p_g=\binom mN$ (Lemma~\ref{lem:ordinary}). We take $\binom mN=0$
when $m<N$.

\begin{maintheorem}\phantomsection\label{thm:main}
Let $X=(f=0)\subset(\mathbb C^N,0)$ be an isolated hypersurface
singularity of multiplicity $m\ge2$, with $N\ge3$. Write $f_m$ for
the initial homogeneous form of $f$. Then
\begin{equation}\label{eq:sharp-bound}
             \mu-N!\,p_g\ \ge\ (m-1)^N-N!\binom mN .
\end{equation}
Equality holds if and only if the projectivized tangent cone
$T=(f_m=0)\subset\mathbb P^{N-1}$ is smooth as a scheme,
or equivalently, if and only if $f$ is semihomogeneous.
\end{maintheorem}

\begin{remark}
For weighted homogeneous $f$, the \mainthmref{} recovers the
YGC, including its equality case. Indeed, smoothness of $T$ and right
equivalence of $f$ to a homogeneous polynomial are then both equivalent
to $\mu=(m-1)^N$ by \cite[Proposition~A]{YZ} and \cite[Theorem~A]{YZ15}.
Our proof differs from that of Fu, Yau and Zuo, who estimate the
number of positive lattice points in the simplex determined by the weights.
\end{remark}

\begin{corollary}\label{cor:durfee}
Under the assumptions of the \mainthmref,
\[
                  \mu-N!\,p_g\ge(m-1)^{N-2}>0.
\]
In particular, $\mu-6p_g\ge m-1$ for surfaces.
\end{corollary}
\begin{proof}
For $m\ge N$, bound the $N-2$ factors other than $m$ and $m-2$ in
$m(m-1)\cdots(m-N+1)$ by $m-1$. This gives
\[
 N!\binom mN\le m(m-2)(m-1)^{N-2}
              =(m-1)^N-(m-1)^{N-2}.
\]
The estimate also holds when $m<N$, since the left side is zero.
Apply \eqref{eq:sharp-bound}.
\end{proof}

\subsubsection*{Outline of the proof}
After the preliminaries in Section~\ref{sec:preliminaries}, we treat
$N\ge4$. Sections~\ref{sec:poles}--\ref{sec:frobenius} use a pole
filtration to bound the ranks of linear tests arising from divisorial
valuations. After division by $p^N$ the upper bound tends to
$(\mu-(m-1)^N)/N!$ as the prime $p$ tends to infinity.
In Sections~\ref{sec:main-columns}--\ref{sec:plane} a count of independent
columns gives the asymptotic lower bound $p_g-\binom mN$,
with strict inequality for singular $T$. For $N=3$,
Sections~\ref{sec:surface} and~\ref{sec:surface-equality} express
a lower bound for $\mu-6p_g-m+1$ in terms of contact orders and
analyze when it vanishes.

\section{Preliminaries}\label{sec:preliminaries}

\subsection{Germs and invariants}\label{sec:invariants}
We work over $\mathbb C$ unless a reduction modulo a prime is
specified. Put $R=\mathbb C\{x_1,\ldots,x_N\}$, with maximal ideal
$\mathfrak m=(x_1,\ldots,x_N)$. Let $f\in\mathfrak m^2$ have an
isolated critical point at the origin. Write
\[
 X=(f=0),\qquad \dim X=N-1,\qquad
 f=\sum_{j\ge m}f_j,\qquad m=\operatorname{ord}_0 f,
\]
where $f_j$ is homogeneous of degree $j$ and $f_m\ne0$. Thus
$f\in\mathfrak m^m\setminus\mathfrak m^{m+1}$. We use $g_i=\partial_i f$
for the partial derivatives and $J_f=(g_1,\ldots,g_N)$ for the
Jacobian ideal.

Write $\ell$ for module length over the local ring in question.
On a sufficiently small Stein representative of $X$, let
$\pi:\widetilde X\to X$ be a resolution that is an isomorphism off
the origin. Our conventions for the Milnor number and geometric genus are
\begin{equation}\label{eq:invariants}
 \mu=\ell(R/J_f),\qquad
 p_g=\dim_{\mathbb C}(R^{N-2}\pi_*\mathcal O_{\widetilde X})_0
     =\dim_{\mathbb C}H^{N-2}(\widetilde X,\mathcal O_{\widetilde X}).
\end{equation}
The last equality follows from Leray and Stein vanishing, since
the higher direct images are supported at zero. In particular, for
a surface we take $H^1$. Passing to the completion of a local ring
does not change the lengths of its finite-length modules.

\begin{definition}\label{def:homogeneity}
A polynomial $f$ is \emph{weighted homogeneous} if there are positive
integers $w_1,\ldots,w_N$ and $b$ such that $\sum_i w_i\alpha_i=b$
for every monomial $x^\alpha$ occurring in $f$. A germ $f$ is
\emph{semihomogeneous} if $f_m$ has an isolated critical point at zero.
Two germs $f$ and $g$ are \emph{right equivalent} if $f=g\circ\Phi$
for a local biholomorphism $\Phi$ fixing zero.
\end{definition}

Euler's identity for $f_m$ shows that semihomogeneity is equivalent
to smoothness of $T=\operatorname{Proj}(\operatorname{gr}_{\mathfrak m}
\mathcal O_{X,0})=(f_m=0)\subset\mathbb P^{N-1}$. Under a change of
coordinates, $f_m$ transforms by the linear part of the change.
The chain rule identifies the Jacobian ideals under the induced
isomorphism, and a resolution may be transported by this isomorphism.
Thus $m,\mu,p_g$ and smoothness of $T$ are invariant under right
equivalence.

\subsection{The defining equation}\label{sec:equation}
Multiplication by a unit preserves $X$, $m$ and $T$. The following
calculation gives the invariance of $\mu$ and will also be used in
the pole filtration.

\begin{lemma}\label{lem:reduction}
For $I=(f)+J_f$ one has
\begin{equation}\label{eq:reduction}
            \ell(R/I^j)=\frac{\mu}{N!}j^N+O(j^{N-1}).
\end{equation}
Consequently $\mu(uf)=\mu(f)$ for every unit $u\in R$.
\end{lemma}
\begin{proof}
We show that $J_f$ is a reduction of $I$, that is,
$I^j=J_f I^{j-1}$ for $j\gg0$. Otherwise the $g_i t$ have a
common zero in the closed fiber of $\operatorname{Proj}R[It]$,
since absence of such a zero gives the equality in high degrees
by Nakayama's lemma. At that point $ft$ is nonzero as a homogeneous
coordinate. A curve through the point meeting $f\ne0$ therefore
gives, after normalization, an arc on which every ratio $g_i/f$
has positive order. This contradicts the chain rule along the arc.

For some fixed integer $c\ge0$ and all sufficiently large $j$, we obtain
$J_f^j\subseteq I^j\subseteq J_f^{j-c}$.
The $g_i$ form a regular sequence, so
$\ell(R/J_f^j)=\mu\binom{j+N-1}N$. This proves \eqref{eq:reduction}.
For a unit $u$ we have $(uf)+J_{uf}=I$. The critical locus of $uf$
is isolated, since any curve of critical points through zero would
lie in $X$ and hence in its singular locus. Applying \eqref{eq:reduction}
to both equations proves the assertion.
\end{proof}

By finite determinacy we may truncate $f$ in sufficiently high
degree. Discarding polynomial factors invertible at zero leaves a
square-free polynomial, so we may use algebraic resolutions.

\subsection{Divisorial orders and adjoints}\label{sec:adjoints}
On a smooth space $W$ let $w=c\,\operatorname{ord}_E$ be a divisorial
order, where $E$ is a prime divisor on a smooth model $Y\to W$ and
$c>0$. We set $w(0)=+\infty$ and
$w(\mathfrak a)=\min_{g\in\mathfrak a}w(g)$. Our log discrepancy
convention is
\[
             A_W(w)=c\bigl(1+\operatorname{ord}_E K_{Y/W}\bigr).
\]
We write $A_{\rm amb}$ for $W=\mathbb C^N$. Rescaling $w$ rescales
both sides of every discrepancy test by the same factor.

We reserve $J$ for $\operatorname{Adj}(f)$, $J_f$ for the Jacobian
ideal and $\mathcal J(\Delta)$ for the multiplier ideal of a rational
divisor $\Delta$.
On an embedded resolution $\nu$ over the origin principalizing
$\mathfrak m$, with strict transform $\widetilde X$, one has
\begin{equation}\label{eq:adjoint-criterion}
 \begin{gathered}
 J=\nu_*\mathcal O(K_{\rm rel}-\nu^*\operatorname{div}(f)+\widetilde X),
 \qquad \ell(R/J)=p_g,\\
 P\in J\quad\Longleftrightarrow\quad
 w(P)+A_{\rm amb}(w)>w(f)\quad\text{for all exceptional $w$ over zero}.
 \end{gathered}
\end{equation}
Here $K_{\rm rel}$ is the relative canonical divisor of $\nu$.
The exceptional components of the chosen resolution suffice for the
test, since further blow-ups preserve the adjoint of a smooth divisor.
For the length formula, residue and Grauert--Riemenschneider vanishing
identify $R/J$ with $\omega_X/\pi_*\omega_{\widetilde X}$. Put $n=N-1$
and let $C$ be the cone of $\mathcal O_X\to R\pi_*\mathcal O_{\widetilde X}$.
By normality and isolatedness, $C$ has cohomology only in positive
degrees, supported at zero. Since $X$ is Cohen--Macaulay, dualizing a
finite-length module into $\omega_X$ gives its dual in degree $n$.
Applying duality to the triangle defining $C$ therefore gives
\[
 \omega_X/\pi_*\omega_{\widetilde X}
 \simeq \mathcal H^1 R\mathcal{H}om_X(C,\omega_X)
 \simeq \mathcal{E}xt^n_X(R^{n-1}\pi_*\mathcal O_{\widetilde X},\omega_X).
\]
The last sheaf has length $p_g$ by \eqref{eq:invariants}.

\subsection{Notation for the estimates}\label{sec:notation}
Set
\[
 d=m-1,\qquad p_0=\binom mN,\qquad r=N-2,\qquad D=d-r=m-N+1 .
\]
For $l\in\mathbb Z$ put $M_l=\mathfrak m^{\max(l,0)}$ and
$c_l=\ell(R/M_l)=\binom{\max(l,0)+N-1}{N}$. In particular,
$c_D=p_0$. We write $r_{\mathrm{loc}}$ for the number of branches at a plane
curve singularity in Sections~\ref{sec:interpolation} and~\ref{sec:trees}.

\begin{lemma}\label{lem:ordinary}
One has $\mu\ge d^N$ and $p_g\ge p_0$. Equality in the first bound
holds precisely for smooth $T$, in which case both bounds are equalities.
\end{lemma}
\begin{proof}
The assertion for $\mu$ follows from \cite[Proposition~A]{YZ}.
For the exceptional divisor of the ordinary blow-up, the orders
of $\mathfrak m$ and $f$ are $1$ and $m$, and the log discrepancy is
$N$. Hence \eqref{eq:adjoint-criterion} gives $J\subseteq M_D$.
If $T$ is smooth, this blow-up resolves $X$ and gives $J=M_D$.
Now use $\ell(R/J)=p_g$.
\end{proof}

\subsection{Gauss orders and counting conventions}\label{sec:gauss}
For a valuation $v$ on a coefficient field and a center $\gamma$
in that field, the \emph{Gauss order} of weight $h\ge0$ is
\[
             w_h\left(\sum_j a_j(y-\gamma)^j\right)
                    =\min_j\{v(a_j)+jh\}.
\]
We call this valuation a disk and write
$D_h(\gamma)=\{\alpha\mid v(\alpha-\gamma)\ge h\}$ for the corresponding
closed disk in an algebraic closure with a chosen extension of $v$.
A derivation $\partial$ costs at most $\lambda$
if $v(\partial g)\ge v(g)-\lambda$ for every $g$ in its domain.

We write $[V^j]H$ for a Laurent coefficient, $a_+=\max(a,0)$ and
$\{a\}=a-\lfloor a\rfloor$. Unless specified otherwise, $\mathbf E$
is the uniform average over the indicated unit cube. The letter $p$
denotes a prime in Sections~\ref{sec:frobenius}--\ref{sec:joint}
and real depth on a tree in Sections~\ref{sec:surface} and~\ref{sec:surface-equality}.

\section{The colength of a pole filtration}\label{sec:poles}

Throughout Sections~\ref{sec:poles}--\ref{sec:plane} we assume $N\ge4$.
Recall that $I=(f)+J_f$ and $g_i=\partial_i f$. The functional
equation $b(s)f^s=P(s)f^{s+1}$ \cite[Theorem~3.3, p.~42]{Kashiwara}
gives $\mathcal Df^{-q}=R[1/f]$ for integral $q\ge1$ beyond all
integer zeros of $b(-s)$. Write $\mathcal D_{\le j}$ for the
analytic differential operators of order at most $j$.

\begin{proposition}\label{prop:length}
For integers $k\ge q$ put $A_k=f^k\mathcal D_{\le k-q}f^{-q}$. Then
\begin{equation}\label{eq:pole-length}
 \ell(R/A_k)=\ell(R/I^{k-q})+O(k^{N-1})
                =\mu k^N/N!+O(k^{N-1}).
\end{equation}
\end{proposition}
\begin{proof}
Inside $P_j=f^{-q-j}R$ compare the filtrations
$F_j=\mathcal D_{\le j} f^{-q}$ and $G_j=f^{-q-j}I^j$.
Both start at $P_0$. The operator symbols make $\operatorname{gr}F$
a finite module over $B=R[\xi_1,\ldots,\xi_N]$. Multiplication by $f^{q+j}$ identifies
$G_j/G_{j-1}$ with $I^j/fI^{j-1}$ for $j>0$ and $G_0$ with $R$ for
$j=0$. We use these identifications to give $\operatorname{gr}G$ its
graded $B$-module structure
\[
       \operatorname{gr}G\simeq R[It]/(ft), \qquad \xi_i\mapsto g_i t .
\]
This module is finite over $B$ since $I=(f,g_1,\ldots,g_N)$.

The two modules have equal cycles. Indeed $F$ is a good filtration, and Ginsburg's
analytic localization formula \cite[Theorem~3.3, p.~352]{Ginsburg}
for the structure sheaf computes the characteristic cycle of
$R[1/f]$ by specializing $\xi=a\,df/f$ to $a=0$.
The closure has algebra $R[It]$ under $(\xi_i,a)=(g_i t,ft)$,
as seen after inverting $f$ and using $f$-torsion freeness.
The nonzerodivisor $ft$ cuts out exactly the indicated special fiber
with its multiplicities.

Put $S=R/(f)$ and $\bar I=IS$. For $U=F,G$, taking the highest
pole gives a graded surjection
$(\operatorname{gr}U)_{>0}\to\bigoplus_{j>0}\bar I^jt^j$
with kernel $K^U$. Multiply by $f^{q+j}$ and reduce modulo $f$,
dividing also by $(-1)^jq\cdots(q+j-1)$ for $F$, so that $\xi_i$
acts by $\bar g_i t$ in both cases. The sequence
\[
 0\longrightarrow K^U_j\longrightarrow P_{j-1}/U_{j-1}
 \longrightarrow P_j/U_j\longrightarrow S/\bar I^j\longrightarrow0
\]
gives finite lengths by induction, starting with $P_0/U_0=0$.
Since $K^U$ has finitely many homogeneous generators, a single
power $\mathfrak m^a$ kills it. At $\mathfrak p=\mathfrak m B$
we thus have
\[
 \ell_{B_{\mathfrak p}}((K^U)_{\mathfrak p})
 =\dim_{\mathbb C(\xi)}
   \bigl(K^U\otimes_{\mathbb C[\xi]}\mathbb C(\xi)\bigr),
\]
because $(R/\mathfrak m^a)\otimes_{\mathbb C}\mathbb C(\xi)$ is a
local Artin ring with residue field $\mathbb C(\xi)$.
The quotient of each graded module by its positive-degree part is killed by all
$\xi_i$, so it vanishes at $\mathfrak p$. Subtracting the common
target at $\mathfrak p$ from the equal cycles gives equal ranks for
$K^F$ and $K^G$ over $\mathbb C[\xi]$. Their Hilbert functions
therefore differ by $O(j^{N-2})$. Subtracting the two length
recurrences and summing up to $j=k-q$ gives the first equality
in \eqref{eq:pole-length}. The second follows from Lemma~\ref{lem:reduction}.
\end{proof}

\section{From divisorial valuations to Gauss disks}\label{sec:disks}

\subsubsection*{Two roots}
Let $F(y,z)$ be $f$ or an affine equation of $T$, and let $W$ be
its smooth ambient space, of dimension $N$ or $N-1$, respectively.
For finitely many divisorial orders $w$ with affine centers take a general
vertical axis. The polynomial has constant nonzero leading
coefficient in $y$, and polarization gives
$w(\partial_y^j F)=\min_{|\nu|=j}w(\partial^\nu F)$ for every $j$.
Extend $w$ to a splitting field, order the roots (with multiplicity)
by decreasing $a_i=w(y-\alpha_i)\ge0$, and put
\[
 \gamma=\alpha_1,\qquad t=a_2,\qquad H=\sum_{i\ge2}a_i,\qquad Q=H+t.
\]
The restriction $v$ to the split base field is trivial or divisorial
up to scale, since adjoining $y$ increases residue transcendence
degree by at most one. For $0\le h\le t$ take the Gauss order
$w_h$ about $\gamma$ with weight $h$ on $y-\gamma$. We use
\begin{equation}\label{eq:disk}
 Q(h):=w_h(F)=\sum_i\min(h,a_i),\qquad
 w_h(\partial^\nu F)\ge Q(h)-|\nu|h .
\end{equation}
Indeed $w_h$ is equivalently obtained by adding to $y$ an independent
increment of weight $h$ over $w$, as $w(y-\gamma)\ge h$. Factorization
gives the equality, and the Taylor term of increment degree $j$ in
the derivative has order at least
$w(\partial_y^{j+|\nu|}F)+jh\ge Q(h)-|\nu|h$.

Let $A$ be the logarithmic order of $dz$ on the base ($0$ for trivial
$v$). Compute in the basis $d\pi/\pi$ for a divisor parameter and
differentials of residue parameters. Logarithmic orders, on a fixed
scale, persist under finite extensions in characteristic zero, since
the ramification index is nonzero and the residue extension separable.
For $t>0$,
\begin{equation}\label{eq:comp}
 w\ge w_t\ \text{on polynomials},\qquad
 w(F)-A_W(w)\le H-A=w_t(F)-A_W(w_t).
\end{equation}
In fact $dz\wedge dy=dz\wedge d(y-\gamma)$ has order at least
$A+a_1$ at $w$ and exactly $A+t$ at $w_t$. For the latter write
$y-\gamma=\pi^e\theta$ after ramification, with $v(\pi^e)=t$
and $\theta$ an independent residue variable. This also proves
divisoriality. For trivial $v$ use $y-\gamma$ itself as parameter.

\subsubsection*{The adjoint tests}
For the divisors over zero computing $J$, take general coordinates
$(y,z)=(y,\rho,z_1,\ldots,z_r)$, $w(\rho)=w(\mathfrak m)=1$.
Exactly $m$ roots reduce to zero by $f_m(1,0)\ne0$ and each has
order at least one, since otherwise the pure term $y^m$ would have
uniquely least order. Thus $t\ge1$. Each disk is itself centered
at zero, so \eqref{eq:comp} gives
\begin{equation}\label{eq:adj}
 P\in J\quad\Longleftrightarrow\quad
 w_t(P)>W-1\text{ on every disk},\qquad W=H-A+1 .
\end{equation}
Include the ordinary order, with $t=1$, $H=d$, $A=N-1$, $W=D$.

\subsubsection*{Derivative costs}
Write $\rho=\pi^e$ after extracting a unit root. At fixed $\rho$
the angular differential matrix of the $z_i$ has Smith exponents
\[
 1\le\lambda_1\le\cdots\le\lambda_r=M,\qquad
 \sum_i\lambda_i=A-1 .
\]
Indeed $v(z_i)\ge1$, and wedging with $d\rho$ gives the sum.
All base derivatives cost at most $M$ in valuation, also after
finite extensions. For $\partial_\rho$ apply $\rho\partial_\rho$
at fixed angles, cancel its values of order at least one on the
$z_i$ by angular derivatives, then divide by $\rho$. Indeed the
inverse angular matrix has entries of order at least $-M$, so
the correcting coefficients have order at least $1-M$.

We use the following flag observation for any such matrix, allowing
logarithmic parameters. For a general ordered basis of the coordinates,
the first $i$ rows have a minor of order $\sum_{j\le i}\lambda_j$
by taking exterior powers. Its inverse gives a derivation sending
coordinate $i$ to one and fixing the preceding and held coordinates.
Its cost is at most $\lambda_i$ by the cofactor bound, since
logarithmic derivations preserve order.

\section{The leading block in a Frobenius expansion}\label{sec:frobenius}

By ordinary order $A_p\subset M_{d(p-q)}$. Thus the rank on $M_{dp}$
of any linear tests vanishing on $A_p$ is at most
\begin{equation}\label{eq:cap}
 \ell(R/A_p)-\ell(R/M_{d(p-q)})
              =(\mu-d^N)p^N/N!+O(p^{N-1}).
\end{equation}
We take $p$ prime. Only the matrix of tests will be reduced modulo $p$.

Fix a divisorial base order $v$ with rational normalization, positive
on all base coordinates, an algebraic center $\gamma$ of positive
order and a rational weight $\tau>0$. Suppose all base derivatives
cost at most $M>0$ and, for $a=\min(\tau,M)$, we have
$w_a(\partial^\nu f)\ge w_a(f)-|\nu|a$.
Select an ordered list $Z_1,\ldots,Z_s$ of base coordinates with
flag costs $\lambda_i$ as in Section~\ref{sec:disks}, holding the remaining
base coordinates $B$ fixed.

The expansion below is the relative Frobenius decomposition in
$y,Z_1,\ldots,Z_s$ over the coefficient ring in $B$. Its coordinate
projections are closely related to the formula for the Cartier
operator on top forms \cite[\S3.3, (6), p.~138]{MS}.
We leave the variables $B$ fixed and estimate only the leading block.

\begin{lemma}\label{lem:block}
For each sufficiently large prime $p$ there are linear tests
vanishing on $A_p$ in characteristic zero with the following
property. On a good fiber of characteristic $p$, write a nonzero
polynomial passing the reduced tests as
\[
 P=\sum_{\ell,e} y^\ell Z^e P_{\ell,e}(y^p,Z^p,B),
             \qquad 0\le\ell,e_i<p .
\]
Let $(\ell,e_s,\ldots,e_1)$ be the lexicographically largest index of
a nonzero block. With $P_{\ell,e}$ evaluated at $(y^p,Z^p,B)$, we have
\begin{equation}\label{eq:block}
 w_\tau(P_{\ell,e})\ge
   p(w_\tau(f)-\tau)-\ell a-\sum_i e_i\lambda_i-O(1).
\end{equation}
The constant depends only on the fixed data, independently of $P$ and $p$.
\end{lemma}

\begin{proof}
Our first test is $w_a(P)\ge(p-q)(w_a(f)-a)$, which holds for
$P\in A_p$ by the product rule in characteristic zero.
If $a=M<\tau$, take every root $\alpha$ of $f$ in the closed disk
$D_M(\gamma)$, that is, every root with $v(\alpha-\gamma)\ge M$.
At each such root impose the bounds
\begin{equation}\label{eq:pole}
 v\big([V^{-j}](P/f^p)(\alpha+V,z)\big)
       \ge -(p-j)M-C,\qquad 1\le j\le p.
\end{equation}
Here $C$ will be fixed independently of $p$.
The roots are simple since $f$ is square-free and has constant
nonzero leading coefficient in $y$. For each such $\alpha$ the
closed disks $D_M(\alpha)$ and $D_M(\gamma)$ coincide. Recenter
at $\alpha$ and write $V=y-\alpha$. Since the initial
polynomial depends on $V$, $w_M(f_y)=w_M(f)-M$. For each base
derivative, differentiation at fixed $V$ and at fixed $y$ both
give order at least $w_M(f)-M$ on $f$. Their difference is
$f_y\partial\alpha$, so $\partial\alpha$ is integral.
Consequently the minimum of $v(c_j)-jM$ on a principal part
$\sum_{j>0}c_j V^{-j}$ drops by at most $M$ per derivative.
The regular part stays regular and analytic multipliers have
integral expansions there. Choose $C\ge0$ so that this minimum
for $f^{-q}$ is at least $-qM-C$ at all the indicated roots.
At most $p-q$ differentiations then give \eqref{eq:pole}.

On reduction let $U=\sum_e Z^eP_{\ell,e}$ in the highest vertical
class. In $P(\gamma+V,z)$ the terms of degree $\ell$ modulo $p$
are exactly $V^\ell U(\gamma+V,z)$. Hence
$w_a(U/f^p)\ge-pa-\ell a-O(1)$. If $a=M<\tau$, the coefficient
in \eqref{eq:pole} for $j=p-\ell$ is exactly
$U(\alpha,z)/f_y(\alpha)^p$, since $(f(\alpha+V,z)/V)^{-p}$
has only powers of $V^p$. The entire principal part of $U/f^p$
therefore consists at each such root of the single term
\[
          \frac{U(\alpha,z)}{f_y(\alpha)^p(y-\alpha)^p}.
\]
Write $c_\alpha=U(\alpha,z)/f_y(\alpha)^p$. By \eqref{eq:pole}
we have $v(c_\alpha)\ge-\ell M-C$. Since
$w_h(y-\alpha)=\min(h,v(\gamma-\alpha))\le h$, the displayed term
has order at least $-ph-\ell M-C$ for $h=M,\tau$.

Subtract these principal parts at all roots in $D_M(\gamma)$.
Every remaining pole lies outside this closed disk, so the remainder
has a convergent expansion in nonnegative powers of $y-\gamma$ there.
As $D_\tau(\gamma)\subseteq D_M(\gamma)$, its $w_\tau$-order is
at least its $w_M$-order. Adding back the principal parts yields
$w_\tau(U/f^p)\ge-p\tau-\ell a-O(1)$. When $a=\tau$ this already
follows from the first test.

Multiply back by $f^p$ and apply the flag derivatives to $U$,
$e_i$ times in descending order of $i$, keeping $y-\gamma$ fixed. They kill $y^p$ and
all other $p$th powers. At each step the later coordinates occur
only to powers divisible by $p$, and smaller blocks disappear at
their first different index. The surviving factorials are units.
The flag costs give \eqref{eq:block}. The estimate still holds for
a selected top block that cancels, with order $+\infty$.
\end{proof}

\subsubsection*{Reduction of the tests and comparison of ranks}
We explain how to choose good fibers simultaneously for a fixed
finite family of disks. In characteristic zero, an order condition
sets to zero all coefficients below a given bound. At a general
smooth point of each divisor use a uniformizer $\pi$ and local
parameters along the divisor. Expand each coefficient in the latter
parameters to obtain scalar linear tests. These expansions detect
vanishing at the generic point, since the local ring of the divisor
injects into its completion.

Choose smooth geometrically integral charts for the divisors on the
base and on the splitting models. Spread the charts, the marked
points and the maps between them over a finitely generated integral
$\mathbb Z$-subalgebra of $\mathbb C$. For an extension of orders keep
the relation $\pi=u(\pi')^e$ between uniformizers, with $u$ a unit,
and a nonzero maximal minor of the differential of the dominant
map of divisors. After shrinking the parameter space these data
preserve dominance and the restriction of the normalized orders.
We also preserve the ramification indices, the local Jacobians,
the flag minors, the disk orders of $f$ and the leading units of
all nonzero differences among roots and centers. In \'etale
coordinates the formal expansions are obtained
recursively using the same inverse Jacobian at every degree.
For the Laurent coefficients we invert the fixed unit series obtained
from $f(\alpha+V,z)/V$ after factoring out its leading coefficient.
Thus the required localization is independent of $p$.

In Sections~\ref{sec:main-columns} and~\ref{sec:joint} we choose
polynomial representatives of bases modulo simultaneous order
conditions, first lowering each threshold by $p^{-1/2}$. There are
only finitely many such quotients. Indeed the thresholds are bounded,
the value groups are discrete and the input degrees are bounded.
At the origin we may truncate in a fixed high degree since all
coordinates have positive order. For each quotient choose a basis
once and preserve a nonzero minor witnessing the independence of its
images. We can therefore include these finitely many choices in the
same localization. Its spectrum has nonempty geometric fibers for all
sufficiently large primes by constructibility. On such a fiber no
nonzero linear combination of the chosen representatives can satisfy
the original bounds with a loss of $O(1/p)$, since this loss is
eventually smaller than $p^{-1/2}$.

For each $p$, independence of the columns under the reduced tests is
witnessed by a finite minor. This minor may depend on $p$. Its
nonvanishing on the fiber implies its nonvanishing in characteristic
zero, which is the direction needed for \eqref{eq:cap}.

The normalized counts are Riemann sums over unit cubes. On each
piece the ranks are bounded and constant away from finitely many
affine walls. Each threshold has nonzero slope in at least one
integration variable, so lowering it by $p^{-1/2}$ leaves the
limiting integrals unchanged.

\section{Rank estimates from the adjoint ideal}\label{sec:main-columns}

\subsection{Lifting forms by a weighted degeneration}\label{sec:lifting}

For a general hyperplane $E'=(\rho=0)\simeq\mathbb P^r$ put $T'=T|_{E'}$,
$V_D=H^0(E',\mathcal O(D))$, $H_D=\dim V_D$ and
\[
 k_T=\operatorname{codim}_{V_D}
 H^0(E',\mathcal J((1-\epsilon)T')(D)),\quad 0<\epsilon\ll1.
\]
Here $V_D=0$ for $D<0$. For $D\ge0$ we claim that the degree-$D$
forms of $J$ modulo $\rho$ span a space of dimension at least $H_D-k_T$.

Recall that on a log resolution $\pi$ of an effective rational
divisor $\Delta$ on smooth $W$,
$\mathcal J(\Delta)=\pi_*\mathcal O(L)$ with
$L=K_{\rm rel}-\lfloor\pi^*\Delta\rfloor$.
For a Cartier divisor $B$ with $B-\Delta$ ample,
Kawamata--Viehweg vanishing \cite[Theorem~2]{KV}, \cite[Theorem~I]{V}
applied to $\pi^*(B-\Delta)$ gives
$H^{>0}(W,\mathcal J(\Delta)(K_W+B))=0$ on projective $W$.
Indeed taking $B$ sufficiently positive first gives
$R^{>0}\pi_*\mathcal O(L)=0$ by Leray and Serre vanishing,
also locally by compactification. Thus for a smooth divisor $S$
not contained in $\operatorname{Supp}\Delta$,
\[
       \mathcal J(\Delta|_S)\subseteq\mathcal J(\Delta)\mathcal O_S,
\]
with equality for a general slice. On a joint resolution restrict
$L-\pi^*S+\widetilde S$ to the strict transform $\widetilde S$.
Adjunction gives the left side after pushforward, with surjectivity
by the vanishing for $L-\pi^*S$. Use $\widetilde S\le\pi^*S$,
with equality for general slices.

Write $x'=(y,z_1,\ldots,z_r)$ and take
\[
 \mathscr F=t^{-m}f(tx',t^2\rho),\qquad
 \Delta=(1-\epsilon)\operatorname{div}(\mathscr F)
                             +\tfrac12\operatorname{div}(\rho).
\]
At $t=0$ the equation is $f_m(x',0)$, independent of $\rho$.
A degree-$D$ form in $x'$ is in the multiplier ideal of this
slice precisely when it belongs to the stated subspace.
Indeed the independent $\rho$ factor imposes no condition.
Blowing up the vertex in the $N-1$ variables gives
$D+N-1=m>(1-\epsilon)m$, and pulling back a resolution of $T'$
along the resulting line bundle gives the remaining tests.

Lift a basis to germs in $\mathcal J(\Delta)$ by restriction, so
their finite jets in $(x',\rho)$ vary regularly with $t$. On a general
$t$-slice the lifts belong to the corresponding multiplier ideal, hence to
$\operatorname{Adj}(\mathscr F_t)$ at zero. In fact after rescaling,
on the fixed exceptional divisors computing $J$ take
$\epsilon w(f)<w(\rho)/2$. This gives the strict adjoint inequalities.
The lifts consequently have order at least $D$ there. Their
degree-$D$ coordinates modulo $\rho$ remain independent on general
slices by a nonzero minor at $t=0$. The rescaling acts by a scalar
on those coordinates. This proves the required dimension bound.

\subsection{A radial interval}\label{sec:radial}

Use grid points $(u,\beta,x)=(\ell,e,i)/p\in[0,1)^N$ and put
\[
 S=u+\sum_{j=2}^r\beta_j,\quad L=S+\beta_1,\quad
 a_0=(1-L)_+-(L-r)_+,\quad \sigma=\lceil a_0-x\rceil .
\]
With $z'=(z_1,\ldots,z_r)$ take the columns
\begin{equation}\label{eq:main}
 y^\ell(z')^e\rho^k G^p,\qquad
 k=p(r-L-a_0+x),\qquad G\in M_{D+\sigma}.
\end{equation}
They lie in $M_{dp}$ since $x-a_0+\sigma\ge0$. Also
$k\ge p(r-1-S)_+$ since $a_0\le\min(r-L,1-\beta_1)$.
At fixed $(\ell,e)$ the $k$ are consecutive.

On each adjoint disk put $a=\min(t,M)$ and
\[
 U=\sum_j(\lambda_j-1)(1-\beta_j)-(a-1)u,\qquad
 h=\mathbf E U=\tfrac12\left(\sum_j(\lambda_j-1)-(a-1)\right)\ge0 .
\]
For each grid point take $G$ from a basis of $M_{D+\sigma}$ modulo
the simultaneous conditions
\begin{equation}\label{eq:main-test}
                   w_t(G)>W+U+a_0-x .
\end{equation}
Here and below we lower the thresholds by $p^{-1/2}$ when choosing
the representatives, as in Section~\ref{sec:frobenius}.

Suppose a nontrivial linear combination of these columns passes the
reduced tests. Apply Lemma~\ref{lem:block} with $Z=z'$, $B=\rho$ and
$\tau=t$. In the largest block occurring in the combination, collect
terms with the same $k=k_i$ and absorb $p$th roots of the scalars
into the representatives. The resulting sum is $\sum_i\rho^{k_i}G_i^p$.
Choose a fixed positive integer $E$ clearing the denominators of the
value groups on these disks. Since $w_t(\rho)=1$, each nonzero term
satisfies
\[
 E w_t(\rho^{k_i}G_i^p)=E k_i+pE w_t(G_i)\equiv E k_i\pmod p .
\]
For $p\nmid E$ the residues are distinct, since the $k_i$ lie in
an interval of $p$ consecutive integers. Thus the order of the sum
is the minimum of the orders of its terms. By \eqref{eq:block}
each nonzero term satisfies
\[
 w_t(G_i)\ge H-ua-\sum_j\beta_j\lambda_j-k_i/p-O(1/p)
            =W+U+a_0-x_i-O(1/p),
\]
where $x_i=i/p$ indexes the radial interval. This contradicts the
choice of representatives on the joint family of disks.

\subsection{A common minor for the order conditions}\label{sec:one-minor}

First count the codimension of \eqref{eq:main-test} on the whole
ring. Over $\mathcal O=\mathbb C[[\rho]]$ use as input columns the
monomials in $x'$ up to a fixed large degree. Higher terms pass
uniformly. Expand on each disk in fractional powers of $\rho$,
group by fractional part $\eta$ of the exponent, remove $\rho^\eta$
and take scalar coordinates of the residue coefficients. This gives
rows $A_i$ of weight $T_i=W-\eta$ over $\mathcal O$. We can truncate
above all thresholds. On the ordinary chart a monomial of degree $l$
gives simply its coordinate times $\rho^l$, with weight $D$.

Since $n>T_i-1$ means $n\ge\lfloor T_i\rfloor$ for integral $n$,
\eqref{eq:adj} says the matrix $B_i=\rho^{-\lfloor T_i\rfloor}A_i$
takes precisely the adjoint inputs into the standard lattice.
Thus the columns of $(B\mid I)$ generate a lattice containing the
standard one with quotient of length $p_g$. Choose a basis from
these generators using as few columns of $B$ as possible.
Expanding along the identity columns leaves a minor $B_0$ on rows
$I_0$ with
\[
 \operatorname{ord}_\rho\det B_0=-p_g,\qquad
 B_0^{-1}\in\rho\operatorname{Mat}(\mathcal O).
\]
Indeed a unit coefficient when expressing a standard vector in
this basis would allow replacement of the corresponding $B$ column.

For rows of a square minor $A_0$ with thresholds $T'_i-x$,
the mean codimension is at least $\sum T'_i-\operatorname{ord}_\rho
\det A_0$. Intersect the image with the lattice of output orders
$\lfloor T'_i-x\rfloor+1$. The index is at least the difference
of determinant orders and each output exponent averages to $T'_i$.
For the chosen rows use $T'_i=T_i+U_i+a_0$. As
$\operatorname{ord}_\rho\det A_0=\sum_{i\in I_0}\lfloor T_i\rfloor-p_g$
and $\mathbf E a_0=0$, the mean codimension is at least
\[
 p_g+\sum_{i\in I_0}\bigl(h_i+\{T_i\}\bigr)
 \ \ge\ p_g+\sum_{i\in I_0}h_i .
\]

When $a_0>0$ append the $H_D-k_T$ lifts of Section~\ref{sec:lifting}.
Their $B$-values are integral. On the rows $I_0$, subtract from each
lift a combination of the old columns with coefficient vector
$B_0^{-1}$ times its vector of values. All coefficients lie in
$\rho\mathcal O$, so this operation preserves the lifts modulo $\rho$.
Their degree-$D$ coordinates modulo $\rho$ are independent. Choosing
the corresponding ordinary rows divided by $\rho^D$ therefore gives
a unit minor. The enlarged matrix is block triangular with unchanged
determinant order. Each new row has $U_i=0$ and shifted threshold
$a_0-x$, gaining
$a_0$ on average in $x$. No addition is needed for $D<0$.

Restricting the inputs costs at most $c_{D+\sigma}$. The probabilities of $\sigma=\pm1$ are the
means of $(\pm a_0)_+$, both $1/N!$ by simplex volume.
Since $c_D=p_0$ and $c_{D+1}+c_{D-1}-2c_D=H_D$, the mean cost
is $p_0+H_D/N!$. The number of main columns divided by $p^N$
thus has lower limit at least
\begin{equation}\label{eq:count}
               p_g-p_0+\sum_{I_0}h_i-k_T/N! .
\end{equation}

\section{Additional columns from a general hyperplane section}\label{sec:joint}

On $b=z_1\ne0$ put $Y=y/b$, $X_i=z_i/b$ for $2\le i\le r$,
$R=\rho/b$ and $F=f_m(Y,1,X,R)$. Here $R$ denotes a coordinate.

\subsection{Sectional disks}\label{sec:sectional-disks}

Resolve $T$ and retain divisors centered in $\operatorname{Sing}T$
with positive-dimensional center, including multiple components.
Include a divisor over the generic point of each positive-dimensional
component of the singular locus by blowing up there if necessary.
These suffice for multiplier tests on a general hyperplane, which
misses the point centers and cuts the resolution transversely.
Apply Section~\ref{sec:disks} to $F$ at these divisors. The reduction
of $F(Y+U,X,R)$ has a double or higher root at $U=0$ since $F,F_Y$
vanish at the center. Thus $H\ge t>0$.

Here are details on taking the slice. Choose the vertical axis
outside $T$ and $b$ generally, with $b$ vanishing on the axis.
Projection in $Y$ is finite on $F=0$. A general affine base
coordinate $R_0$ is therefore nonconstant on each projected center.
Work over a countable algebraically closed field of definition of
these data. Take $R=R_0-\zeta$ with $\zeta$ transcendental over it.
The slice $R=0$ is the generic fiber over $R_0$ extended to
$\mathbb C$. On the splitting model the extended divisor dominates
both the original divisor and the base divisor (the entire base
for trivial $v$). Pass to the generic fiber of these maps and take
all geometric branches. Dominance covers every target branch and
the orders of local parameters and units persist, since every
branch meets the original dense opens generically. By generic
smoothness $R$ is a free parameter there. In particular
\eqref{eq:comp} applies on the slice, so the tests
$w'_t(P)\ge H-A$ for the induced disks imply the multiplier tests
for $(1-\epsilon)T'$. The generic choice of $\zeta$ is made only in
characteristic zero. For reduction we mark a smooth point on each
required branch and retain $R$ among the local parameters on the
base model, together with a divisor parameter when $v$ is nontrivial.

At fixed $R$ the logarithmic matrix for the $X_i$ has exponents
$0\le\lambda_2\le\cdots\le\lambda_r=M$ of sum $A$, unchanged
on the slice. Indeed $dR$ adds a unit row, so every base derivative
costs at most $M$. Take zero exponents for trivial $v$. The flag
conditions here and over the origin are simultaneous dense open
conditions on ordered coordinates. One may choose $b,\rho$ in
either order after the axis, and the remaining basis changes
modulo $b,\rho$ realize all linear changes of the $X_i$.

\subsection{The additional rank}\label{sec:additional-rank}

Set $D_*=\max(D,0)$, $V=\mathbb C[Y,X]_{\le D_*}$ and
$c=\min(r-1,d-D_*)\ge1$. Thus $c=r-1$ when $D\ge0$.
We also allow the disks in Section~\ref{sec:plane} with these parameter
properties. We only use the derivative bound in \eqref{eq:disk}
at $h=\min(t,M)$.
For $u,\beta_i,z\in[0,1]$, $i\ge2$, let $B(u,\beta,z)$ denote
the codimension in $V$ of the simultaneous conditions
\begin{equation}\label{eq:slice-test}
  w'_t(P)\ge H-u b_*-\sum_{i=2}^r\beta_i\lambda_i-zQ,\qquad
  b_*=\min(t,M),\quad Q=H+t .
\end{equation}
\begin{proposition}\label{prop:joint}
With $S=u+\sum_{i\ge2}\beta_i$ and integration over unit cubes,
\begin{equation}\label{eq:joint}
 \frac{\mu-d^N}{N!}-(p_g-p_0)
        \ge \sum_{I_0}h_i+\mathcal R_+-k_T/N!,
 \qquad
 \mathcal R_+=\int(c-S)_+ B(u,\beta,z)\,du\,d\beta\,dz .
\end{equation}
\end{proposition}
\begin{proof}
Extend the base by giving $b$ independent Gauss weight $Q$, and
give $y-b\gamma$ weight $Q+h$. Write $\widetilde w$ for this disk
at $h=t$. For $0\le h\le t$ the order of $f$ is $mQ+Q(h)$,
where $Q(h)=w_h(F)$. At $h=\min(t,M)$ each $\partial^\nu f$ has order at least
$mQ+Q(h)-|\nu|(Q+h)$ by \eqref{eq:disk}. Indeed each derivative
lowers the homogeneous degree by one and uses at most one affine
derivative with regular coefficients. Higher terms gain at least
$Q\ge Q(h)$ and distinct $b$-degrees cannot cancel.
The new base is divisorial. For nontrivial $v$ write $b=\pi^e\theta$
with $v(\pi^e)=Q$ and keep $\theta$ an independent residue parameter
through reduction. For trivial $v$ use $b$ itself.

The flag costs for $z_2,\ldots,z_r$ at fixed $b,\rho$ are
$Q+\lambda_i$, since the derivatives are scaled by $b^{-1}$.
All base derivatives cost at most $Q+M$, using
$b^{-1}(b\partial_b-R\partial_R-\sum X_i\partial_{X_i})$ for
$\partial_{z_1}$. Thus Lemma~\ref{lem:block} applies to $f$ with
weights $Q+t,Q+M$, including when $F$ has multiple factors.

Take $(u,\beta,z)=(\ell,e,n)/p$ on the half-open grid with
$e=(e_2,\ldots,e_r)$. For integers $0\le k<p(c-S)$ add
\[
          b^{pd+n}Y^\ell X^e R^k P(Y,X)^p
\]
using representatives for \eqref{eq:slice-test} as in Section~\ref{sec:frobenius}.
These are polynomials since $\ell+\sum e_i+k+pD_*\le pd$.

In a nontrivial combination passing the reduced tests, choose the
largest $(\ell,e_r,\ldots,e_2)$ occurring. If only main columns occur
there, refine by $e_1$ and use Section~\ref{sec:radial}. Otherwise
choose a degree $pd+n$ containing an added column in this block.
After removing $y^\ell\prod_{i\ge2}z_i^{e_i}$, its degree component
is $b^{pd+n-pS}U(Y^p,X^p,R)$.

Apply \eqref{eq:block} to the entire block. We can compute its order
on the model for $F$ with $b$ adjoined, since the extended orders
on the splitting model for $f$ restrict to the given orders there.
For nontrivial $v$ the residue of $b/\pi^e$ is independent of
the residue variables for $w_t$. Hence
\[
 \widetilde w\Bigl(\sum_j b^j U_j(Y,X,R)\Bigr)
     =\min_j\{jQ+w_t(U_j)\}.
\]
For trivial $v$ this is the same Gauss formula with $b$ as parameter.
Consequently the chosen component satisfies
\[
 \begin{aligned}
 (pd+n-pS)Q+w_t(U)
 &\ge p(dQ+H)-\ell(Q+b_*)-\sum_{i\ge2}e_i(Q+\lambda_i)-O(1),\\
 w_t(U)&\ge p\left(H-u b_*-\sum_{i\ge2}\beta_i\lambda_i-zQ\right)-O(1).
 \end{aligned}
\]
Let $k$ be the smallest exponent among the added columns in this
degree and block. By \eqref{eq:main} the main terms have $R$-degree
at least $p(r-1-S)_+$, whereas $k<p(c-S)\le p(r-1-S)$. Thus
\[
 U=R^k U_*,\qquad U_*(Y,X,0)=P_*(Y,X)^p,
\]
where $P_*$ is the combination of representatives at this $k$ with
$p$th roots of the scalar coefficients.

Since $v(R)=0$, we have $w_t(U_*)=w_t(U)$. On the model for $F$,
expand $U_*$ in $Y-\gamma$ near a general point of each marked branch.
The coefficients are regular there. Divisibility of each coefficient
by a power of the divisor parameter persists modulo $R$, since
$R$ and that parameter are part of a regular system of parameters.
For trivial $v$ one need only preserve the vanishing of the low
coefficients. Thus $p w'_t(P_*)\ge w_t(U)$ on every branch. This
argument uses the splitting model for $f$ only to obtain the bound
before restriction.

After division by $p$ we obtain \eqref{eq:slice-test} with a loss of
$O(1/p)$, contradicting the choice of representatives.
The number of choices of $k$, divided by $p$, tends to $(c-S)_+$.
Now \eqref{eq:cap} and \eqref{eq:count} give \eqref{eq:joint}.
\end{proof}

\subsubsection*{The case $k_T=0$}
If $k_T=0$, \eqref{eq:joint} gives \eqref{eq:sharp-bound} since
each $h_i$ and $\mathcal R_+$ are nonnegative. For strictness suppose
that $T$ is singular.
A positive-dimensional singular locus supplies a disk with $H>0$.
The constant $1\in V$ fails \eqref{eq:slice-test} near $u=\beta=z=0$,
so $\mathcal R_+>0$ even for $D<0$.

Now suppose the singular locus is finite. If $p_g=p_0$,
Lemma~\ref{lem:ordinary} gives $\mu>d^N$, so assume $p_g>p_0$.
Keep only the ordinary adjoint test and divisors centered at the
singular points on the blow-up. Elsewhere the exceptional divisor $E$
and strict transform $F_1$ have normal crossings. With $w(E)=1$
the blow-up discrepancy satisfies $A_Y(w)\ge1+w(F_1)$ by logarithmic
differentials, hence $w(f)-A_{\rm amb}(w)\le D-1$ there.
For each remaining nonordinary test all $z_i/\rho$ have constant
residue, so $\lambda_1>1$. Thus $h\ge
\frac12\sum_{j<r}(\lambda_j-1)>0$. The minor in Section~\ref{sec:one-minor}
must contain such a row, as ordinary rows alone have colength
$p_0<p_g$. This proves strictness. It remains to prove
$N!\mathcal R_+>k_T$ for $k_T>0$.

\section{Sections of dimension at least three}\label{sec:higher}

Assume $r\ge3$ and $k_T>0$, so $D\ge0$ and $c=r-1$.
For $\theta=1,1/2$ let $I_\theta$ be the ideal of affine polynomials
satisfying $w'_t(P)\ge\theta(H-A)$ on all the disks obtained
from the resolution in Section~\ref{sec:sectional-disks}. Write
$k_\theta=\dim V/(I_\theta\cap V)$. We have
\[
                   k_T\le k_1\le 2^r k_{1/2}.
\]
The first inequality follows from the multiplier tests. For the
second take a degree-compatible monomial order. If $X^\alpha$ is
standard for $I_1$, then $X^{\lfloor\alpha/2\rfloor}$ is standard
for $I_{1/2}$, taking floors componentwise and including $Y$.
Otherwise square a polynomial with this leading monomial and
multiply by the remaining monomial to contradict standardness,
since $I_{1/2}^2\subset I_1$. Each image has at most $2^r$
preimages. Counting in degrees at most $D$ gives the claim even
for ideals of infinite colength.

Choose $k_{1/2}$ independent scalar coefficient rows on $V$ from
the disk expansions defining $I_{1/2}$. Each row detects an order
$\omega<(H-A)/2$ on one disk. It belongs to \eqref{eq:slice-test} for a
$z$-interval of length
\[
          \frac{(H-\omega-u b_*-\sum_i\beta_i\lambda_i)_+}{Q},
\]
since the numerator is at most $H\le Q$. Every subset of these rows
is independent, so we may sum their contributions.

On the unit $r$-cube let $Z=\int g$, $W=\int u g$ for
$g=(r-1-S)_+$. Integrate $r-1-S$ and add back the opposite
simplex by reflection to get
\[
    Z=\frac r2-1+\frac1{(r+1)!},\qquad
    L_r:=Z-2W=\frac16-\frac r{(r+2)!}.
\]
As $0<L_r\le Z/2$, $b_*\le M\le A$ and $Q\le2H$, the contribution
of each row to \eqref{eq:joint} is at least
\[
 \frac{Z(H-\omega)-W(A+b_*)}{Q}
       \ge \frac{(Z/2)(H-A)+L_r A}{Q}
       \ge \frac{L_r}{2}.
\]
Consequently
\[
  N!\mathcal R_+\ge\frac{(r+2)!/6-r}{2^{r+1}}k_T>k_T .
\]
At $r=3$ the factor is $17/16$, and the numerator more than
doubles at every step. Proposition~\ref{prop:joint} therefore gives
strict inequality in this case.

\section{Plane sections}\label{sec:plane}

Suppose $N=4$ and $D=m-3\ge0$. The measure in \eqref{eq:joint}
has mass $1/6$. After normalization, $C=u+\beta$ has density
$6C(1-C)$ on $[0,1]$. We prove that the supplementary contribution
is at least $k_T/24$, strictly more if $k_T>0$.

First let $T'$ be reduced. Put $V_l=H^0(\mathbb P^2,\mathcal O(l))$,
identified on the affine chart with polynomials of degree at most $l$.
We will use a finite family of disks with $A=M=1$ and $t\ge1$.
In this section we abbreviate the order $w'_t$ on the slice to $w_t$.
For these disks let $B(C,z)$ be the codimension in $V_D$ of the
simultaneous conditions \eqref{eq:slice-test}, written as
\begin{equation}\label{eq:plane-test}
                     w_t(P)\ge (1-z)Q-t-C .
\end{equation}
It suffices to show
\begin{equation}\label{eq:plane-mean}
           \mathbf E_C\int_0^1 B(C,z)\,dz\ge k_T/4
           \qquad\text{with strict inequality if } k_T>0 .
\end{equation}

\subsection{Disks over the singular points}\label{sec:plane-disks}

Take the chart to contain all singular points of the reduced support
and the vertical direction transverse to their branches. At such
a point write $c$ for its local multiplicity, set $x=X-X_0$,
$y=Y-Y_0$ and normalize
by $v(x)=1$. Then the local Weierstrass equation
$F_0=\prod_{i=1}^c(y-\alpha_i)$ has distinct Puiseux roots of order
at least one. Cluster them by contact order. At every splitting of a
cluster take the Gauss disk centered at any root $\alpha$ in it, with
parameter $t$ equal to the splitting order. Thus
\[
          Q=w_t(T')=\sum_i\min(t,v(\alpha_i-\alpha))\ge c,
                 \qquad w_t(T'_Y)=Q-t .
\]

To realize these disks in Section~\ref{sec:joint}, work first over
the algebraic closure of the function field of $R_0$ from
Section~\ref{sec:sectional-disks}. Write $x=X-X_0(R_0)$,
$y=Y-Y_0(R_0)$ along each singular point and take $x=\pi^e$ with
$e$ clearing the Puiseux denominators. A disk of weight $t$ is
unchanged if its center is altered by a term of order at least $t$.
We can therefore truncate all the roots beyond the largest splitting
order. A finite separable base change suffices for these coefficients.
On an \'etale open set they are regular and the first nonzero
coefficients of all root differences of the reduced support remain
nonzero. This preserves the disks and their contact orders on a
general slice.

The parameter $R$ is free and
$dX\wedge dR=e\pi^e(d\pi/\pi)\wedge dR$, so $A=M=1$.
At weight one the disk gives ordinary order in $(x,y)$. In moving
coordinates
\[
 \left.\partial_R\right|_{X,Y}
 =\left.\partial_R\right|_{x,y}
     -X_0'(R_0)\partial_x-Y_0'(R_0)\partial_y .
\]
Thus every derivative lowers this order by at most one. This is
the bound needed at $h=\min(t,M)=1$, also when we choose the disks
using only simple components of a nonreduced section and compute
$Q$ on the full equation.

\subsection{Interpolation and the local quotient}\label{sec:interpolation}

Return to the reduced curve. In the completed local ring
$\mathcal O=\mathbb C[[x,y]]$ let
$\mathfrak a=\mathcal J((1-\epsilon)T')$ for $0<\epsilon\ll1$.
Put $q_i=xP(x,\alpha_i)/F'_0(\alpha_i)$, where the prime denotes
the derivative in $y$. For the chosen disks,
\[
 P\in\mathfrak a
 \quad\Longleftrightarrow\quad w_t(P)\ge Q-t-1\ \text{on all disks}
 \quad\Longleftrightarrow\quad
 v(q_i)\ge0\ \text{for all }i .
\]
Indeed the disk discrepancy is $1+t$, so letting $\epsilon$ decrease
gives the first implication. At the last splitting of root $i$,
$Q-t=v(F'_0(\alpha_i))$, and evaluation at $\alpha_i$ can only increase
the order. Conversely, up to a regular summand,
\[
                     P/F_0=\sum_i\frac{q_i}{x(y-\alpha_i)} .
\]
For any divisorial order centered at the point and normalized by
$w(x)=1$, extend it by adjoining $x^{1/e}$. The logarithmic order
of $dx\wedge d(y-\alpha_i)$ gives $A_{\mathbb C^2}(w)\ge1+w(y-\alpha_i)$.
Thus $w(P/F_0)\ge-A_{\mathbb C^2}(w)$, as required. Along the components
the multiplier condition is automatic.

Write $r_{\mathrm{loc}}$ for the number of local branches and
$\Delta=\sum_{i<j}v(\alpha_i-\alpha_j)$. We claim
\begin{equation}\label{eq:plane-length}
             k:=\ell(\mathcal O/\mathfrak a)
                        =\Delta-(c+r_{\mathrm{loc}}-2)/2 .
\end{equation}
Work modulo $F_0$ in the basis $1,y,\ldots,y^{c-1}$ over $\mathbb C[[x]]$.
The determinant of $P\mapsto(q_i)$ has order $c-\Delta$ by Vandermonde.
The image of $\mathfrak a$ consists of integral tuples compatible
with Puiseux conjugacy and satisfying $\sum q_i\in x\mathbb C[[x]]$.
Indeed in the inverse interpolation formula
$P=x^{-1}\sum_i q_i F_0/(y-\alpha_i)$, only the leading coefficient
requires this extra condition, since $v(\alpha_i)\ge1$.
Before that one scalar condition, each branch of degree $a$ contributes
the lattice $\mathbb C[[x^{1/a}]]$ in its $a$ conjugate coordinates.
Its determinant order is $\sum_{j=0}^{a-1}j/a=(a-1)/2$ by the basis
of fractional powers. The index is therefore
$(c-r_{\mathrm{loc}})/2+1-(c-\Delta)$, proving \eqref{eq:plane-length}.

Set $\theta=1-z$ and let $Q_*=\min_t Q$ over the chosen disks
at each point. We weaken \eqref{eq:plane-test} to
\begin{equation}\label{eq:plane-ideal}
       I(C,z)=\{P\mid w_t(P)\ge\theta Q-t-b\ \text{on all disks}\},
                 \qquad b=\max(C,1-Q_*z).
\end{equation}
Since $zQ+b\ge1$, this ideal contains $\mathfrak a$. The multiplier
quotient has finite support. As $D+3=m>(1-\epsilon)m$, the vanishing
in Section~\ref{sec:lifting} makes $V_D$ surject onto the sum of its local
quotients. Hence $k_T=\sum k$ and $B(C,z)\ge\sum\ell(\mathcal O/I(C,z))$.

\subsection{One estimate for every contact tree}\label{sec:trees}

In the contact tree start at order zero and omit single-root tails.
An edge $e$ has length $l_e$ and carries $c_e$ roots, so
$\Delta=\sum_e l_e\binom{c_e}{2}$. For $0\le\theta<1$ put
$n_e=\lfloor\theta c_e\rfloor$, $n=\lfloor\theta c\rfloor$ and
$g_a(\theta)=\sum_{j=1}^{a-1}(a\theta-j)_+$. We use
\begin{equation}\label{eq:tree-length}
   \ell(\mathcal O/I)\ge
          L(\theta):=\sum_e l_e g_{c_e}(\theta)-nb .
\end{equation}
Choose $n$ Puiseux points whose paths traverse each edge $n_e$ times
in total. At a split the sum of the child counts is at most the
parent count. Stop the excess points there by adding to the center
distinct general multiples of $x^t$, avoiding the child directions.
Pairwise contact then equals common path length.

Extend scalars to a common ramified power series ring with $x=u^e$.
This extension is free of rank $e$, so the length after base change
is $e$ times the original length. We divide lengths by $e$ throughout
this calculation, in agreement with $v(x)=1$. The evaluation image
of $\mathcal O$ after extension contains the lattice from
$1,y,\ldots,y^{n-1}$, of determinant order
$\sum_e l_e\binom{n_e}{2}$ by Vandermonde. For elements of the
extended ideal, evaluation at a point satisfies the threshold of its
terminal disk in \eqref{eq:plane-ideal}. Along its path $\theta Q-t$ gains
$l_e(\theta c_e-1)$ per edge. Subtracting the determinant order from
the sum of the thresholds proves \eqref{eq:tree-length}, since
$n_e(\theta c_e-1)-\binom{n_e}{2}=g_{c_e}(\theta)$.

Let $t_0$ be the first splitting order. The first edge has length
$t_0\ge1$ and $Q_*=ct_0$. Direct integration gives
\[
 \int_0^1 g_a\,d\theta=\frac14\binom a2+\frac{(a-1)(a-2)}{24},
 \qquad
 \mathbf E\int_0^1 nb\,dz\le\frac{c-1}{4}+\frac{3(c-1)}{20Q_*}.
\]
Indeed $n\le c-1$ almost everywhere, $\int n\,dz=(c-1)/2$,
$b-C=(1-C-Q_*z)_+$ and $\mathbf E(1-C)^2=3/10$.

Use also the integrality of the colength. On
$J_j=[j/c,(j+1)/c)\cap[0,1-(1-C)/Q_*]$ for $1\le j<c$,
we have $n=j$, $b=C$, and $L$ is convex with slope at least
$jQ_*$ by the first edge. Hence
\[
 \int_{J_j}(\lceil L\rceil-L)\,d\theta
                     \ge |J_j|/2-1/(8jQ_*).
\]
Indeed under $v=L(\theta)$ the inverse derivative is nonincreasing
and at most $1/(jQ_*)$. Integrate by parts using the primitive
$\{v\}(1-\{v\})/2\in[0,1/8]$ of $\lceil v\rceil-v-1/2$.
Since $\sum_{j<c,\ j\ge1}1/j\le c/2$, the mean gain is at least
$(c-1)/(2c)-(c+4)/(16Q_*)$.

Combining with \eqref{eq:plane-length} and retaining the first edge's
extra term in the integral of $g_c$ gives
\[
 \mathbf E\int_0^1\ell(\mathcal O/I)\,dz-\frac k4
 \ge \frac{Q_*(c-1)(c-2)}{24c}-\frac{c-r_{\mathrm{loc}}}{8}
                +\frac{c-1}{2c}-\frac{17c+8}{80Q_*}.
\]
Assume $k>0$. For $c\ge4$ substitute $Q_*\ge c$, $r_{\mathrm{loc}}\ge1$ to get
at least $1/80$. For $c=3$ we get $11/240$ or more if $r_{\mathrm{loc}}\ge2$,
and at least $29/2880$ otherwise since Puiseux conjugacy forces
$t_0\ge4/3$. For $c=2$, two branches give $t_0\ge2$ and strict
positivity. For one branch $t_0$ is a nonintegral half-integer
at least $3/2$. On the omitted end interval $L=t_0-1$ is then
half-integral, giving a further mean gain $1/(4Q_*)$ and a total
margin at least $1/8-11/(80t_0)>0$. Summing the local bounds proves
\eqref{eq:plane-mean}.

\subsection{Repeated components}\label{sec:repeated}

Write $T'=C_0+\sum_j n_j B_j$ with $C_0$ reduced, the $B_j$ distinct
irreducible components outside $C_0$ and $n_j\ge2$. Set
\[
   g=\sum_j(n_j-1)\deg B_j,\qquad p_{\rm rep}=\sum_j n_j\deg B_j\le 2g,
   \qquad h(q)=\dim V_D-\dim V_{D-q}.
\]
We assume $g>0$. Define $k_{C_0}$ in degree $D-p_{\rm rep}=\deg C_0-3$,
taking zero for negative degrees. Multiplication by $\prod B_j^{n_j}$
preserves the multiplier conditions from $C_0$ to $T'$ by comparison
on every divisor. Since $h(i)-h(i-1)=(D+2-i)_+$, we get
\[
                  k_T\le k_{C_0}+h(p_{\rm rep})<k_{C_0}+2h(g).
\]
Indeed the increments are nonincreasing and $h(1)>h(g+1)-h(g)$.

Take all repeated $Y$-roots of $F$ over $\overline{\mathbb C(X,R)}$.
Their multiplicities persist on a general slice since the leading
coefficient is constant and the discriminant of the square-free part
remains nonzero over $\mathbb C(X)$. For trivial base valuation and
$t=1$, the derivative bound at weight zero is automatic. At a root
of $B_j$ we have $A=M=0$, $Q=n_j$, $H=n_j-1$, and $w_1(P)$ is
the vanishing order at that root. Applying \eqref{eq:slice-test}
to every conjugate gives, by Gauss's lemma and monicity up to scalars,
\[
       G_z\mid P\quad\text{in }\mathbb C[X,Y],\qquad
       G_z=\prod_j B_j^{(n_j-1-\lfloor zn_j\rfloor)_+}.
\]
The degree lies in $[0,g]$ and has mean $g/2$. By concavity the mean
codimension $h(\deg G_z)$ is at least $h(g)/2$.

For $\deg C_0<3$ we have $k_{C_0}=0$. Otherwise test
$G_z V_{D-p_{\rm rep}}$ in this kernel on the splitting disks of
$C_0$, computing $Q$ on $T'$. The exponents in $G_z$ are bounded by
$(1-z)n_j$, so
\[
      (1-z)w_t(T')-w_t(G_z)\ge(1-z)w_t(C_0).
\]
If $G_zP$ passes the full tests, $P$ passes those for $C_0$.
By \eqref{eq:plane-mean} in degree $\deg C_0-3$ the mean additional
rank is at least $k_{C_0}/4$. In either case
$\mathcal R_+\ge(h(g)/2+k_{C_0}/4)/6>k_T/24$.
This proves the \mainthmref{} for $N=4$ by \eqref{eq:joint}
and completes the proof for $N\ge4$.\qed

\section{The surface inequality}\label{sec:surface}

In three variables we express $\mu$ and bound $p_g$ using the same
contact orders. We work in characteristic zero.

\subsection{The discriminant tree}\label{sec:discriminant}

In general coordinates Weierstrass preparation gives
\[
 P=Y^m+\sum_{j<m}c_j(z,y)Y^j,\qquad \operatorname{ord}c_j\ge m-j .
\]
Let $\alpha_i$ be its roots and
$\Delta=\prod_{i<j}(\alpha_i-\alpha_j)^2\ne0$. Take $z=0$ transverse
to the reduced discriminant. Form the tree $\mathcal R$ of the distinct
Puiseux graphs $y=\psi(z)$ of $\Delta=0$, allowing auxiliary lines
$y=\nu z$. Paths coincide up to depth $p$ when their truncations
$\phi$ in orders $<p$ agree. Cut the rays at large rational depths.
For a rational depth $p$ on an edge use $y=\phi+z^p\eta$ with
$\eta$ general. For $i\ne j$ define $s_{ij}$ first at these depths
and extend it by the piecewise affine description below. Write
\[
 s_{ij}=\operatorname{ord}_z(\alpha_i-\alpha_j),\quad
 \lambda_{ij}=s_{ij}',\quad
 K=\sum_{i\ne j}\lambda_{ij},\quad B=\sum_{i\ne j}\lambda_{ij}^2,
\]
with prime denoting $d/dp$. Labels are local. We integrate in $dp$
along each edge once, with depth increasing away from the origin.

After $z=u^L$ for $L$ sufficiently divisible, the graphs split.
Blow up their common points from the origin and follow each graph
to the cutoff. Each meets the newest exceptional curve transversely
away from the older curves. Each step has depth $1/L$. The graphs,
exceptional curves and strict transform of $u=0$ form a normal
crossings boundary. A local cover extracting roots of its coordinates
splits $P$ by finite abelian monodromy and boundedness. The product
formula for $\Delta$ makes each difference a boundary monomial
times a unit.

For $n/L<p<(n+1)/L$ the crossing coordinates are
$(y-\phi)/u^n,u^{n+1}/(y-\phi)$. Thus the $s_{ij}$ are piecewise
affine with leading terms of the differences
$c_{ij}z^{s_{ij}}\eta^{\lambda_{ij}}$, $c_{ij}\ne0$. On final rays use
$u,y-\psi$. We subdivide at all changes in the finitely many comparisons
of affine expressions below. Enlarging $L$ to realize these rational
depths merely subdivides the sectors by monomial substitutions.
On the common initial edge
\begin{equation}\label{eq:initial-slope}
          s_{ij}=p\lambda_{ij},\qquad\lambda_{ij}\ge1\quad(0<p<1),
\end{equation}
since in $(z/y,y)$ near zero $\Delta$ is a power of $y$ times a
unit and the coefficients of $P$ give $\operatorname{ord}_z\alpha_i\ge p$.

\subsubsection*{Balancing}
At an interior vertex the outward slopes of each $s_{ij}$ sum to
zero after averaging over compatible labels. In fact, over the
exceptional curve $E$ of that depth take the smooth model $C$
of one component in the splitting field. For $F=\alpha_i-\alpha_j$
take the residue of $F^r/u^a$ with order zero along $C$, $r>0$.
At a point of ramification index $e$ of $C\to E$, the order of this
residue divided by $re$ is the outward slope, by the monomial
description, also at infinity where the crossing coordinates have
product $u$. Directions outside the tree have slope zero. Weighting
by $e/\deg(C/E)$ gives the assertion by the degree of a principal
divisor. The same averaging works simultaneously for all pairs.

\subsection{A triangular basis and the genus}\label{sec:genus}

On each sector cluster the sheets by the ultrametric contacts. For
each nonsingleton cluster $C$ with splitting contact $s_C$, set
$\delta_C=s_C-s_{\rm parent}$, starting at parent height zero.
Give each singleton the list $(0)$. At $C$ merge the child lists in
increasing order into $(U_j)$, retaining labels and each child's order.
Set
\[
 W_{C,j}=j\delta_C+U_j\quad(0\le j<|C|).
\]
Write $W_j$ for the outer list, $g_j=W_j'$ and
$\alpha_0,\ldots,\alpha_{m-1}$ for its ordering. The lists are
nondecreasing, and insertion of a zero length only merges lists.
For $A_j(Y)=\prod_{i<j}(Y-\alpha_i)$ we have
\begin{equation}\label{eq:triangular-order}
  W_j=\operatorname{ord}_z A_j(\alpha_j)
       =\min_a\operatorname{ord}_z A_j(\alpha_a),
  \qquad \sum_j g_j=K/2 .
\end{equation}
Indeed at $C$ the $j$ earlier choices contribute $j\delta_C$ at
every remaining root, and by induction each child's next unused
entry gives its minimum additional order. The ordering works at
both ends of a closed sector by continuity.

Write $X=(P=0)$, $P_L=P(Y,u^L,y)$ and $X_L=(P_L=0)$. As $z=0$ cuts a reduced
curve, $X_L$ too has an isolated singularity. By cyclic symmetry
test $\operatorname{Adj}(P_L)$ separately on $u^i G(Y,z,y)$,
$0\le i<L$. Extend any divisorial order $v$ over the origin to $w$
upstairs. The Jacobian gives $A(w)=A(v)-(L-1)w(u)$ in the same scale.
Indeed logarithmic orders of forms persist under finite extensions
by separability and tame ramification, and $dz=Lu^{L-1}du$.
Thus $w(u^iG)+A(w)>w(P_L)$ implies
\[
 v(G)+A(v)>v(P)+(L-1-i)w(u)\ge v(P).
\]
By \eqref{eq:adjoint-criterion}, $\operatorname{Adj}(P_L)$ is contained
in the extension of $\operatorname{Adj}(P)$. Taking colengths and
using freeness of rank $L$ gives
\begin{equation}\label{eq:cover-genus}
               Lp_g(X)\le p_g(X_L).
\end{equation}

Over small Stein representatives let $S$ be the blown-up plane
above and $\mathcal B$ the normalization of
$\mathcal T=\mathcal O_S[Y]/(P_L)$. Locally the normalized covering
is a quotient of the smooth root cover, by monodromy off the boundary
and normality. These quotient singularities are rational. Indeed,
pull back their resolution to the smooth cover and normalize the
dominating component. It is finite over the resolution, so pullback
on $H^1(\mathcal O)$ is injective by the trace divided by the degree.
Normality and Leray give a further injection into $H^1(\mathcal O)$
of a resolution of this component, which vanishes since it is a
modification of a smooth surface. The quotient $\mathcal B/\mathcal T$
is supported on the exceptional locus. We obtain
\[
 p_g(X_L)=h^1(S,\mathcal B)=-\chi(S,\mathcal B/\mathcal T),
\]
since $\mathcal T$ is free with vanishing higher cohomology and both
sheaves have identical global sections by normality of $X_L$.

Let $\mathcal B_j$ consist of sections of $\mathcal B$ whose unique
meromorphic representatives of degree $<m$ in $Y$ have degree at most
$j$, and put $\mathcal B_{-1}=0$. For $0\le j<m$ the leading
coefficient induces an isomorphism
\[
 \mathcal B_j/\mathcal B_{j-1}\simeq \mathcal O_S(D_j),
 \qquad D_j=\sum_E\lfloor L W_j(p_E)\rfloor E ,
\]
where $E$ runs over the exceptional curves of depths $p_E$.
To see the bound along $E$, expand an integral polynomial in the
monic basis $A_i$ and evaluate successively at $\alpha_0,\ldots,\alpha_j$.
At $\alpha_i$ all later terms vanish. By \eqref{eq:triangular-order}, a term
integral at its pivot is integral at every root. Induction therefore
bounds the pole of the leading coefficient by $\lfloor LW_j(p_E)\rfloor$,
since $\operatorname{ord}_E z=L$. Away from the exceptional locus
normality of $X_L$ excludes other poles.

For surjectivity at a crossing, use the ordering on the intervening
sector. By continuity it realizes \eqref{eq:triangular-order} at both endpoints.
Each deck transformation of the local root cover preserves the
boundary divisors and permutes the roots. Averaging $A_j$ over the
group gives a monic polynomial satisfying both bounds simultaneously.
At a smooth point of the boundary only one bound is needed.
Multiply the average by any local section of $\mathcal O_S(D_j)$.
The values on all sheets have no divisorial poles and hence are
holomorphic on the smooth cover. Their elementary symmetric functions
are invariant and descend to $S$, giving a monic equation for the
product. This proves the asserted surjectivity. The induced filtration
of $\mathcal B/\mathcal T$ has quotients
$\mathcal O_S(D_j)/\mathcal O_S$.

Let $d_{j,E}$ be the increment of $\lfloor LW_j\rfloor$
from the previous depth to $p_E$, starting at zero. This excess over pullback
changes the relative Euler characteristic by $-d_{j,E}(d_{j,E}-1)/2$ by summing
$\chi(\mathcal O_{\mathbb P^1}(-a))=1-a$ in either direction.
Thus $2p_g(X_L)=\sum_{j,E}d_{j,E}(d_{j,E}-1)$.
Fix the finite subdivision into affine pieces before refining to
the $1/L$ mesh. Choose $L$ sufficiently divisible that $Lp$ and
all $LW_j(p)$ are integers at the endpoints of these pieces.
Along each piece the increments are $\lfloor g_j\rfloor$ or
$\lceil g_j\rceil$ and their mean is exactly $g_j$ by telescoping.
Linear interpolation of $d(d-1)$ between consecutive integers gives
\begin{equation}\label{eq:genus-integral}
 \frac{2p_g(X_L)}L=
 \int_{\mathcal R}\sum_j\bigl(g_j^2-g_j+\rho(g_j)\bigr)\,dp ,
 \qquad \rho(t)=\{t\}(1-\{t\}).
\end{equation}

\subsection{The Milnor number from the same lists}\label{sec:milnor}

For each split $C$ put $R_C=\sum_{D\supseteq C}|D|\delta_D$.
If sheets $i,j$ separate at $C$, let $a_i,b_j$ be their respective
entries in the two child lists. Define
\[
 q_{ij}=R_C+3\max(a_i,b_j)-a_i-b_j,\qquad
 \Phi=2\sum_{i<j}\lambda_{ij}(q_{ij}-p).
\]
We claim
\begin{equation}\label{eq:flux}
             \Phi'=3\sum_j g_j^2+B/2-K .
\end{equation}

Prove the identity on any cluster of size $n$ with parent height
reset to zero. First
\[
                 \sum_{i<j}q_{ij}=\sum_j(3j+1-n)W_j .
\]
Indeed both sides gain $n\binom n2\delta_C$ from the first length.
For the merged list the difference from the sum over child lists
is $3\max(a_i,b_j)-a_i-b_j$ per cross pair, proving the formula by induction.
Now vary $v=\delta_C'$ formally, keeping all descendant increments
fixed, using either compatible ordering at a tie. The derivatives
of $\lambda_{ij},q_{ij}',g_j$ with respect to
$v$ are $1,n,j$. Hence
\[
 \partial_v\left(2\sum_{i<j}\lambda_{ij}q_{ij}'\right)
  =2\sum_j(3j+1-n)g_j+2n\sum_jg_j
  =\partial_v\left(3\sum_jg_j^2+B/2\right).
\]
At $v=0$ both quantities split into the corresponding child sums,
since all cross slopes vanish. This proves \eqref{eq:flux} by induction.

We next prove cancellation of the outward values of $\Phi$ at an
interior vertex of depth $p_*$. Fix two distinct children $U,V$
of a split in the limiting cluster tree. Put
\[
 c_{UV}=\sum_{i\in U,\,j\in V}(q_{ij}-p_*) ,
\]
using the limiting entries. In every adjacent refinement the
inserted lengths tend to zero. Hence $R_C$ has the same limit at the
split separating $U$ and $V$, and their two lists enter the merged
lists unchanged as multisets. The sum $c_{UV}$ is therefore independent
of the refinement and of the ordering at ties.

In any given direction all pairs between $U$ and $V$ separate at the
same split and have a common outward slope. Their contribution is
\[
 \frac{2c_{UV}}{|U|\,|V|}
       \sum_{i\in U,\,j\in V}\lambda_{ij}^{\rm out}.
\]
The sum over all such unordered pairs of children at all splits
is invariant under compatible relabelings. We may thus average over
these labelings and then sum over directions. The balancing identity
of Section~\ref{sec:discriminant} gives zero. At depth zero all
$q_{ij}$ vanish.

To evaluate the other ends write $\mathcal A=\mathbb C\{Y,z,y\}/(P_Y)$.
The polar intersections satisfy
\[
 \ell(\mathcal A/(z,P_y))=\operatorname{ord}_y\Delta(0,y)-m+1,\qquad
 \ell(\mathcal A/(P,P_y))=\mu+\ell(\mathcal A/(z,P_y)).
\]
Indeed on $\mathcal A/(z)$ the identity $dP=P_y\,dy$ gives
$\operatorname{ord}P=\operatorname{ord}P_y+\operatorname{ord}y$
on normalized branches. Sum with generic lengths as weights, using
that the norm of $P$ on the free algebra of rank $m-1$ is a constant
times $\Delta$. Repeat on $\mathcal A/(P_y)$ with $dP=P_z\,dz$.
Both $P_z$ and $z$ are parameters by isolatedness and the first
calculation. The curves are complete intersections, so these sums
compute lengths.

On a terminal graph $y=\psi$ choose $L$ divisible enough to split
the distinct roots of $P(Y,z,\psi(z))$. At a root $Y_0$ of multiplicity
$k>1$, $P_y$ is generically nonzero by the second intersection.
Let $D_{\rm out}$ be the product of the differences of $Y_0$ from
all outside roots, counted with multiplicity. Over the Puiseux field
the implicit function theorem gives
\[
 y-\psi=-\frac{D_{\rm out}}{P_y}(Y-Y_0)^k
              +O\bigl((Y-Y_0)^{k+1}\bigr)
 \qquad\text{on }P=0,
\]
where $P_y$ is evaluated at $(Y_0,z,\psi)$. Put
$s=(p+\operatorname{ord}_z P_y-\operatorname{ord}_z D_{\rm out})/k$.
Substitute $y=\psi+z^p\eta$ and $Y=Y_0+z^s W$ into $P$. For large
$p$ the only terms of least order are $D_{\rm out}z^{ks}W^k$ and
$P_y z^p\eta$. Indeed every other term contains a higher power of
$Y-Y_0$, a mixed factor or a higher power of $y-\psi$.
The initial polynomial has $k$ simple roots for general $\eta$.
Their lifts give a single split with contact $s$ and slope $1/k$,
while the outside contacts are constant.

Since $R_C$ sums
contacts with all sheets truncated at $s_C$, and the child entries
are zero, we have $q_{ij}=ks+\operatorname{ord}_z D_{\rm out}$.
The contribution of this group to $\Phi$ is therefore
\[
       2\binom{k}{2}\frac{1}{k}(q_{ij}-p)
       =(k-1)\operatorname{ord}_z P_y .
\]
On $P=0$ the derivative of $y$ with respect to $Y$ is $-P_Y/P_y$,
of order $k-1$ in $Y-Y_0$. Hence the generic length of $P=P_Y=0$
along this branch is $k-1$. Summing the contributions gives
$\ell(\mathcal A/(P,P_y))$, since the base change multiplies both
orders and lengths by $L$.
Auxiliary lines contribute zero. By \eqref{eq:initial-slope},
$\operatorname{ord}_y\Delta(0,y)=\int_0^1 K\,dp$. Integrating
\eqref{eq:flux} therefore gives
\begin{equation}\label{eq:milnor-integral}
 \mu=m-1+\int_{\mathcal R}\left(3\sum_j g_j^2+B/2-K\right)\,dp
             -\int_0^1 K\,dp .
\end{equation}

\subsection{The angular permutation}\label{sec:angular}

At general rational depth and small nonzero $z$ let $\tau$ be
the permutation of sheets as $\eta$ goes around the unit circle,
$h_i$ the cycle length of sheet $i$ and $A=\sum_i(1-h_i^{-2})$.
Then
\begin{equation}\label{eq:angular-spectrum}
                       6\sum_j\rho(g_j)=A .
\end{equation}
Indeed average $A_j$ over $\langle\tau\rangle$ and evaluate at all
roots to form column $j$ of a matrix. Orders are at least $W_j$
since $\tau$ preserves contacts. Every product contributing at that
order has leading term a constant times $z^{W_j}\eta^{g_j}$ since
the order agrees with $W_j$ throughout the subdivided edge.
The determinant is Vandermonde by monicity, of order exactly
$\sum_j W_j$. Thus the constant column vectors at these orders
form a basis. Continuation permutes rows and multiplies the leading
columns by $\exp(2\pi i g_j)$, giving the spectrum of $\tau$.
Each cycle contributes $\sum_{l=0}^{h-1}\rho(l/h)=(h-h^{-1})/6$.

For distinct sheets in the same cycle,
$\lambda_{ij}\in h_i^{-1}\mathbb Z\setminus\mathbb Z$. They return
after $h_i$ turns, so $h_i\lambda_{ij}$ is integral.
If $\lambda_{ij}$ were integral, the power of $\tau$ taking $i$
to $j$ would preserve the leading term of $\alpha_i-\alpha_j$.
Summing around the orbit would then give a nonzero leading term,
whereas the differences telescope to zero. In particular each
same-cycle pair contributes at least $1/h_i^2$ to $B$.
We obtain
\begin{equation}\label{eq:angular-bounds}
 B\ge\sum_i(h_i-1)/h_i^2,\qquad
 K\ge\sum_i(1-1/h_i),\qquad B+K\ge A.
\end{equation}
To prove the bound for $K$, note that $K$ is the winding number
of $\Delta$ along the circle, by the leading terms of the root
differences. At each branch value inside the circle a local cycle
of length $h$ contributes at least $h-1$ to the discriminant order
by Puiseux expansion. The minimum number of transpositions in a
factorization of $\tau$ is $\sum_i(1-1/h_i)$. Since $\tau$ is the
product of the local monodromies, this number is at most the sum
of their transposition lengths. Adding the bounds for $B$ and $K$
gives the last inequality in \eqref{eq:angular-bounds}.

For $0<p<1$, \eqref{eq:initial-slope} gives $\lambda_{ij}\ge1$ for
all distinct sheets and $\lambda_{ij}\ge1+1/h_i$ within a cycle.
Consequently
\[
 B-K=\sum_{i\ne j}\lambda_{ij}(\lambda_{ij}-1)
       \ge\sum_i(h_i-1)(1+1/h_i)/h_i=A .
\]
By \eqref{eq:cover-genus} it suffices to bound $\mu-6p_g(X_L)/L$.
Subtract three times \eqref{eq:genus-integral} from
\eqref{eq:milnor-integral}. The quadratic terms in $g_j$ cancel,
and \eqref{eq:triangular-order} and \eqref{eq:angular-spectrum} give
$3\sum_j(g_j-\rho(g_j))=(3K-A)/2$. We conclude that
\[
 2(\mu-6p_g-m+1)\ge
 \int_0^1(B-K-A)\,dp+\int_{\mathcal R\setminus[0,1]}(B+K-A)\,dp
 \ge0 .
\]

\section{The equality case for surfaces}\label{sec:surface-equality}

Under equality the two integrands above vanish on every open edge.
For distinct sheets this gives
\[
\begin{array}{c|cc}
& \text{different cycles} &\text{same cycle}\\\hline
0<p<1 & \lambda_{ij}=1 &\lambda_{ij}=1+1/h_i\\
p>1   & \lambda_{ij}=0 &\lambda_{ij}=1/h_i
\end{array}
\]
Indeed the first bound is termwise. For the second \eqref{eq:angular-bounds}
first fixes the absolute values, then their sum equals $K$, forcing
nonnegative signs.

Let $G$ be the reduced equation of $P_m=0$. Choose $z=0$ to cut $G$
transversely at smooth points, and the vertical direction transverse
to all branches at its singularities. If $G$ is smooth and
$P_{m+1}|_G\ne0$, also require its zeros to avoid $z=0$ and have
vertical transversality. These choices are general since preparation
rescales $f_m$ and rescales $f_{m+1}$ modulo $f_m$.

At $[\xi:1:\nu]$ use $U=Y/z$, $V=y/z-\nu$ and
\[
 \mathcal F=z^{-m}P=P_m(U,1,\nu+V)+zP_{m+1}(U,1,\nu+V)+O(z^2).
\]
Include the auxiliary line $y=\nu z$ for each point under consideration.
Take $V=z^a S$ with $S$ general. For all sufficiently small rational
$a>0$, the depths $p=1+a$ lie in a single affine sector.
A singularity of $G$ here provides two distinct Puiseux roots with
contact $\kappa\ge1$ in $V$ by
transversality. At each of them $\mathcal F$ has order at least
one, so some root of this monic polynomial differs by order at
least $1/m$. For $a\kappa<1/m$ the two lifted roots therefore
give $Y$-contact $1+a\kappa$. Since only finitely many affine
contact functions occur on this sector, one must have slope $\kappa$,
contradicting the second row. Hence $G$ is smooth and therefore
irreducible by B\'ezout.

Write $P_m=G^h$ after rescaling and suppose $h>1$. On $0<p<1$ the
$Y/y$-roots cluster in groups of $h$ near simple roots of $G(U,0,1)$.
By \eqref{eq:initial-slope} and the first row each group is one cycle and the
$Y/y$-contacts within it are $p/h$. Thus $G$ cannot divide $P_{m+1}$.
Otherwise with vertical parameter $w=G(Y/y,z/y,1)$ we would have
$w^h+ywB+y^2C=0$ with $B,C$ regular, forcing every $w$ to have
order greater than $p/h$.

At a zero of order $\ell$ of $P_{m+1}|_G$ use the preceding $U,V$
chart with $w=G(U,1,\nu+V)$. Then
\[
          \mathcal F=w^h+z(V^\ell A(V)+wB+zC),\qquad A(0)\ne0 .
\]
Set $V=z^a S$ and $w=z^q W$, where $q=(1+a\ell)/h>a\ell$ for
small $a>0$. After division by $z^{1+a\ell}$ the terms involving
$wB$ and $zC$ have positive order. The $h$ simple roots of
$W^h+A(0)S^\ell$ lift, so all pairwise $Y$-contacts in the group
are $1+q$. Their common slope $\ell/h>0$ places them in one cycle
of length $h_i\ge h$. The second row gives $\ell/h=1/h_i\le1/h$,
hence $\ell=1$.

The strict transform on the ordinary blow-up $\mathcal Y$ is
therefore smooth except possibly at these simple zeros, where
$w,z,B'=VA(V)+wB+zC$ are coordinates and $\mathcal F=w^h+zB'$.
For every divisorial order $v$ over the origin,
$A_{\mathcal Y}(v)>v(\mathcal F)$ at such a point, since
$dw\wedge dz\wedge d\mathcal F=z\,dw\wedge dz\wedge dB'$
gives $A_{\mathcal Y}(v)\ge v(w)+v(\mathcal F)$. At a smooth point
of the strict transform, a center contained in it also lies in the
exceptional plane and has codimension at least two. At the generic
point of the center, a second regular parameter vanishes there
along with $\mathcal F$, giving the same strict inequality.
For centers outside the strict transform it follows from
$v(\mathcal F)=0$. The relative canonical divisor of the blow-up
is twice the exceptional plane, so
\[
 v(P)-A_{\rm amb}(v)<(m-2)v(\mathfrak m).
\]
Every element of $\mathfrak m^{m-2}$ therefore satisfies
\eqref{eq:adjoint-criterion}. The ordinary blow-up gives the reverse
inclusion, whence
\[
 \operatorname{Adj}(P)=\mathfrak m^{m-2},\qquad p_g=\binom m3 .
\]
Since $h>1$, the tangent cone is nonreduced and Lemma~\ref{lem:ordinary}
gives $\mu>(m-1)^3$, contradicting equality. Hence $h=1$.
The converse follows from the same lemma. This completes the proof
of the \mainthmref.\qed

\end{document}